\documentclass[11pt,twoside]{article}

\usepackage{a4wide}
\usepackage{amsfonts}
\usepackage{amssymb}
\usepackage{amsmath}
\usepackage{graphicx}
\usepackage{xcolor}
\usepackage{tikz}

\newcommand{\ignore}[1]{}

\def\@begintheorem#1#2{\par\bgroup{\sc #1\ #2. }\it\ignorespaces}
\def\@opargbegintheorem#1#2#3{\par\bgroup{\sc #1\ #2\ (#3). } \it\ignorespaces}
\def\@endtheorem{\egroup}
\newtheorem{theorem}{Theorem}[section]
\newtheorem{corollary}[theorem]{Corollary}
\newtheorem{lemma}[theorem]{Lemma}

\newtheorem{example}[theorem]{Example}
\newtheorem{proposition}[theorem]{Proposition}
\newtheorem{question}[theorem]{Question}
\newtheorem{definition}[theorem]{Definition}
\newcommand{\bt}[1]{\begin{theorem}\label{#1}}
\newcommand{\bc}[1]{\begin{corollary}\label{#1}}
\newcommand{\bl}[1]{\begin{lemma}\label{#1}}
\newcommand{\be}[1]{\begin{example}\label{#1}}
\newcommand{\bp}[1]{\begin{proposition}\label{#1}}
\newcommand{\bq}[1]{\begin{question}\label{#1}}
\newcommand{\ba}[1]{\begin{algorithm}\rm\label{#1}}
\newcommand{\bd}[1]{\begin{definition}\rm\label{#1}}{\normalsize }

\newcommand{\et}{\end{theorem}}
\newcommand{\ec}{\end{corollary}}
\newcommand{\el}{\end{lemma}}
\newcommand{\ee}{\end{example}}
\newcommand{\ep}{\end{proposition}}
\newcommand{\eq}{\end{question}}
\newcommand{\ed}{\end{definition}}

\def\R{\mathbb{R}}

\begin{document}

\title{\bf Concave Degree Sequence Optimization}

\date{}

\author{Shmuel Onn
\thanks{\small Technion - IIT. Email: onn@technion.ac.il}}

\maketitle

\begin{abstract}
The degree sequence optimization problem is to find a subgraph of a given graph
minimizing the sum over all vertices of a given function at that vertex evaluated at the
subgraph degree of that vertex. The problem is NP-hard even when each function is either
convex or concave, but strongly polynomial time solvable when all functions are
convex. Here we show it is strongly polynomial time solvable also
when all functions are concave.

\end{abstract}

\section{Introduction}
\label{introduction}

Let $G=(V,E)$ be a given simple graph. For edge subset $S\subseteq E$ and vertex $v\in V$
let $d_v(S)$ denote the degree of $v$ in the spanning subgraph $(V,S)\subseteq G$.
For each $v\in V$ let $f_v:\R\rightarrow\R$ be a given function. These functions
induce a function $F$ on subsets $S\subseteq E$ by the expression
$$F(S)\ :=\ \sum_{v\in V} f_v(d_v(S))\ .$$ 

We are interested in the following optimization problem denoted {\bf DSO} for brevity.

\vskip.2cm\noindent{\bf Degree Sequence Optimization.}
Given $G=(V,E)$ and $f_v:\R\rightarrow\R$ for each $v\in V$, solve
$${\bf DSO}:\quad \min\ \left\{F(S)\ :\ S\subseteq E\right\}\ .$$

\be{matching}{\bf Matching.}
Given graph $G=(V,E)$, let $f_v(x):=(x-1)^2$ for all $v$. Then the optimal value of DSO is $0$
if and only if $G$ has a perfect matching. Indeed, $f(S)\geq 0$ for any $S\subseteq E$,
with equality if and only if $d_v(S)=1$ for all $v\in V$, that is, $S$ is a perfect matching.
\ee

When each $f_v$ is convex then the problem is strongly polynomial time solvable \cite{AS,BH,DO}.
Here we complete the picture and show that the same holds when each $f_v$ is concave.

\bt{concave}
DSO over any $G$ and any concave $f_v$ is strongly polynomial time solvable.
\et

In contrast, when some of the functions may be convex and some concave, DSO is NP-hard, see \cite{DO}.
But over complete graphs and complete bipartite graphs, DSO with all functions the same $f_v=f$,
can be solved in polynomial time for arbitrary $f$, see \cite{DLMO} and \cite{KO} respectively.

\section{Proof}
\label{proof}

Let $G=(V,E)$ be a given graph and let $f_v$ be a given concave function for each vertex $v\in V$.
For each $v$ and $s$ let $g_v(s):=f_v(s+1)-f_v(s)$. Consider any $s\leq t$. By concavity of $f_v$,
\begin{equation}
\label{concave1}
f_v(s+1)\ =\ f_v\left({t-s\over t-s+1}s+{1\over t-s+1}(t+1)\right)
\ \geq\ {t-s\over t-s+1}f_v(s)+{1\over t-s+1}f_v(t+1)\ , 
\end{equation}
\begin{equation}
\label{concave2}
f_v(t)\ =\ f_v\left({1\over t-s+1}s+{t-s\over t-s+1}(t+1)\right)
\ \geq\ {1\over t-s+1}f_v(s)+{t-s\over t-s+1}f_v(t+1)\ .
\end{equation}
Rearranging inequalities \eqref{concave1} and \eqref{concave2},
and combining the resulting new inequalities,
we obtain
\begin{equation*}
g_v(s)\ =\ f_v(s+1)-f_v(s)\ \geq\ {f_v(t+1)-f_v(s)\over t-s+1}\ \geq\ f_v(t+1)-f_v(t)\ =\ g_v(t)\ .
\end{equation*}
We claim that the set function $F:2^E\rightarrow\R$ induced from the functions $f_v$ is submodular.
Consider any $S\subseteq T\subset E$ and $e=\{u,v\}\in E\setminus T$.
Adding the edge $e$ to $S$ or $T$ increases the degree of each of $u,v$
by one and does not change the degrees of other vertices. Therefore
$$\hskip-.1cm F(S\uplus\{e\})-F(S)=f_u(d_u(S)+1)-f_u(d_u(S))+f_v(d_v(S)+1)-f_v(d_v(S))
=g_u(d_u(S))+g_v(d_v(S)),$$
$$\hskip-.15cm F(T\uplus\{e\})-F(T)=f_u(d_u(T)+1)-f_u(d_u(T))+f_v(d_v(T)+1)-f_v(d_v(T))
=g_u(d_u(T))+g_v(d_v(T)).$$

\vskip.3cm\noindent
Since $S\subseteq T$ we have $d_u(S)\leq d_u(T)$ and $d_v(S)\leq d_v(T)$. Therefore, by what just proved
above, this implies $g_u(d_u(S))\geq g_u(d_u(T))$ and $g_v(d_v(S))\geq g_v(d_v(T))$, which further implies
$$F(S\uplus\{e\})-F(S)\ =\ g_u(d_u(S))+g_v(d_v(S))
\ \geq\ g_u(d_u(T))+g_v(d_v(T))\ =\ F(T\uplus\{e\})-F(T)\ .$$
So $F$ is submodular, hence can be minimized, and DSO solved, in strongly polynomial time \cite{Sch}.\break

\section*{Acknowledgments}

Shmuel Onn was partially supported by the Dresner chair at the Technion.

\end{document}